\documentclass[12pt, amscd]{amsart}
\usepackage{amscd}
\usepackage{verbatim}
\usepackage{pb-diagram,pb-xy}
\usepackage{bm}
\usepackage{tikz-cd}

\usepackage{amssymb}

\usepackage{xy}
\xyoption{all}

\numberwithin{equation}{section}

\DeclareMathAlphabet{\cat}{OT1}{cmss}{m}{sl}

\numberwithin{equation}{section}

\newtheorem{theorem}[equation]{Theorem}

\newtheorem{proposition}[equation]{Proposition}

\newtheorem{lemma}[equation]{Lemma}
\newtheorem{corollary}[equation]{Corollary}

\theoremstyle{definition}
\newtheorem{remark}[equation]{Remark}
\newtheorem{example}[equation]{Example}

\newtheorem*{itheorem}{Theorem}
\newtheorem*{icorollary}{Corollary}

\renewcommand{\(}{\bigl(}
\renewcommand{\)}{\bigr)}

\newcommand{\m}{^{\times}}

\newcommand{\llg}{\longrightarrow}
\newcommand{\tens}{\otimes}
\newcommand{\inv}{^{-1}}

\newcommand{\iso}{\stackrel{\sim}{\to}}

\newcommand{\sep}{\mathrm{sep}}

\newcommand{\diag}{\mathrm{diag}}

\newcommand{\CH}{\operatorname{CH}}
\newcommand{\SB}{\operatorname{SB}}

\renewcommand{\Im}{\operatorname{Im}}

\newcommand{\Ker}{\operatorname{Ker}}
\newcommand{\Coker}{\operatorname{Coker}}

\newcommand{\ind}{\operatorname{ind}}
\newcommand{\ch}{\operatorname{char}}

\newcommand{\Spec}{\operatorname{Spec}}
\newcommand{\SK}{\operatorname{SK}}

\newcommand{\SL}{\operatorname{SL}}

\newcommand{\gSL}{\operatorname{\mathbf{SL}}}

\newcommand{\gGL}{\operatorname{\mathbf{GL}}}

\newcommand{\gPGL}{\operatorname{\mathbf{PGL}}}

\newcommand{\End}{\operatorname{End}}
\newcommand{\Hom}{\operatorname{Hom}}

\newcommand{\Nrd}{\operatorname{Nrd}}
\newcommand{\ra}{\rightarrow}
\newcommand{\xra}{\xrightarrow}

\newcommand{\A}{\mathbb{A}}
\renewcommand{\P}{\mathbb{P}}
\newcommand{\Z}{\mathbb{Z}}

\newcommand{\PP}{\mathbb P}

\newcommand{\cL}{\mathcal L}
\newcommand{\cO}{\mathcal O}

\newcommand{\Sum}{\operatornamewithlimits{\textstyle\sum}}

\newcommand{\Coprod}{\operatornamewithlimits{\textstyle\coprod}}

\DeclareMathOperator{\pr}{pr}

\title[Suslin's Conjecture]
{Suslin's Conjecture on the group $\SK_1$ of a central simple algebra}

\date{December, 2026}


\author{Sanghoon Baek}
\address{Department of Mathematical Sciences, KAIST, 291 Daehak-ro,
Yuseong-gu, Daejeon 34141, Republic of Korea}

\email{sanghoonbaek@kaist.ac.kr}
\thanks{The first author was supported by the National Research Foundation of Korea (NRF) grant funded by the Korea government (MSIT) (No.~RS-2026-25471364).}

\author{Alexander Merkurjev}
\address
{Department of Mathematics\\
University of California\\
Los Angeles, CA 90095-1555\\
 USA}

\email {merkurev@math.ucla.edu}

\begin{document}
\maketitle

\begin{abstract}
In 1991, A.~Suslin conjectured that if the index of a central simple algebra $A$ is not square-free,
then the reduced Whitehead group of $A$ is nontrivial generically. We prove this conjecture.
An immediate application is that the algebraic group $\gSL_1(A)$ of reduced norm $1$ elements in such an
algebra $A$ is not a retract rational variety.
\end{abstract}

\section{Introduction}

Let $A$ be a central simple algebra over a field $F$. The \emph{reduced norm}
homomorphism $A^\times \to F^\times$ yields a homomorphism
\[
\Nrd: K_1(A) \to F^\times=K_1(F).
\]
The kernel $\SK_1(A)$ of $\Nrd$ is the \emph{reduced Whitehead group} of $A$.
If $A$ is a division algebra,
\[
\SK_1(A)=\{a\in A^\times\ :\ \Nrd(a)=1\}/{[A^\times,A^\times]}
\]
(see \cite[\S 23]{Draxl83}).

Wang proved in \cite{Wang50} that if the index $\ind(A)$ of $A$ is a square-free integer, then $\SK_1(A)=0$.
He also proved that the reduced Whitehead group is always trivial if $F$ is a number field.
Platonov in \cite{Platonov75} found examples of $A$ with nontrivial $\SK_1(A)$.

In 1991, Suslin conjectured in \cite{Suslin91b} that if $\ind(A)$ is not square-free, then
the reduced Whitehead group $\SK_1(A)$ of $A$ is \emph{generically nontrivial}, i.e., there is a field extension $L/F$
such that $\SK_1(A\tens_F L)\neq 0$.

Suslin's Conjecture was proved in the case when $\ind(A)$ is  divisible by $4$: in \cite{Merkurjev93} in the case
$\ch(F)\neq 2$ (with the help of the algebraic theory of quadratic forms and Rost's description of $\SK_1(A)$ for
a biquaternion algebra $A$) and in \cite{Merkurjev06} for arbitrary $F$.

In this paper we prove Suslin's Conjecture (Theorem \ref{mainnew}):
\begin{itheorem}
Let $A$ be a central simple algebra over a field $F$  such that $\ind(A)$ is not divisible by $\ch(F)$. If $\ind(A)$ is not square-free, then there is a field extension $L/F$
such that $\SK_1(A\tens_F L)\neq 0$.
\end{itheorem}

In fact, the characteristic assumption can be removed (see Remark \ref{charrest}).

The proof of the conjecture modulo a result on the Chow groups of Severi-Brauer varieties was written more than 10
years ago. Recently this result, namely that the Chow groups of the Severi–Brauer variety of a central simple algebra of $p$-primary index, 
$p \neq\ch(F)$, are torsion free in dimensions at most $p-2$ (Theorem \ref{thm:main}), became available.

We prove that $\SK_1(A\tens_F L)\neq 0$ for the ``generic" field $L$ the function field of the special linear group $\gSL_1(A)$
of reduced norm $1$ elements of $A$.
Rost's theory of cycle modules \cite{Rost98a} and spectral sequences associated to fibrations of algebraic varieties are the main tools of the paper. We also use Chow motives of Severi-Brauer varieties, Gillet's higher Chern classes, Suslin's computation of $K$-cohomology groups of certain group varieties. 

We prove the following application of the main theorem.
The group $\SK_1(A)$ coincides with the group of $R$-equivalence classes in $\gSL_1(A)$ (see Section \ref{mainthm}).
In particular, in the case when $\ind(A)$ is not square-free, the
generic non-triviality of the reduced Whitehead group of $A$ implies that $\gSL_1(A)$ is not a retract rational variety. 
Note that if $\ind(A)$ is square-free, $\gSL_1(A)$ is known to be a retract rational variety.

We prove the following retract rational classification for the group $\gSL_1(A)$ (see Corollary \ref{retrat}).
\begin{icorollary}
Let $A$ be a central simple algebra over $F$. Then the following are equivalent:
\begin{enumerate}
\item The algebraic group $\gSL_1(A)$ is a retract rational variety;

\item $\SK_1(A_L)=0$ for every field extension $L/F$;

\item  The index $\ind(A)$ is square-free.
\end{enumerate}
\end{icorollary}

We use the following notation in the paper.
The base field is always denoted by $F$.
A \emph{variety} over $F$ is an integral separated scheme $X$ of finite type over $F$.
If $K/F$ is a field extension, we write $X_K$ for the scheme $X\times_{\Spec F} \Spec K$.

\medskip

\section{Preliminaries}

Let $Y$ be a smooth variety over a field, $\pr\colon Y\times\PP^r\to Y$ 
the projection and $h\in\CH^1(\PP^r)$ the hyperplane class. 

\begin{lemma}\label{eq:pbf}
\[
 K_0(Y\times\PP^r)=\Coprod_{i=0}^{r}K_0(Y)\,[O(-i)],\qquad
 \CH(Y\times\PP^r)=\Coprod_{i=0}^{r}\CH(Y)\,h^i
\]
Moreover, $\pr_*(bh^i)=0$ for $i<r$ and $\pr_*(bh^r)=b$ for
$b\in\CH(Y)$.
\end{lemma}

\begin{proof}
Use the projective bundle theorems \cite[\S8, Theorem~2.1]{Quillen73} 
\cite[Theorem~3.3(b)]{Fulton84} and  \cite[Proposition~3.1(a)]{Fulton84}. 
\end{proof}

For
$u\in K_0(Y)$ of rank $s$ we have the following formula for the total Chern class $c$ of $u\,[O(j)]$:
\begin{equation}\label{eq:twist}
 c(u\,[O(j)])=\sum_{k\ge0}c_k(u)\,(1+jh)^{s-k}.
\end{equation}
This formula holds for $u=[E]$, where $E$ is a vector bundle over $Y$ by
\cite[Remark~3.2.3 and Example~3.2.2]{Fulton84} and extends by additivity to any class $u$ in $K_0(Y)$.

\section{Chow groups of Severi-Brauer varieties}\label{sbvar}

In this section we prove certain properties of Severi-Brauer varieties. The key statement is
Theorem \ref{thm:main}.

Let $A$ be a central simple algebra of degree $n$ over $F$. Write $X=\SB(A)$ for the
\emph{Severi-Brauer} variety of rank $n$ right ideals of $A$ (see \cite[\S 1.C]{Book}).
The dimension of $X$ is equal to $n-1$.
The variety $X$ has a point
over a field extension $L/F$ if and only if $A$ is split over $L$.

If $A$ is split, i.e., $A=\End(V)$ for a vector space $V$ of dimension $n$, the variety $X$
is isomorphic to the projective space $\P(V)$ of lines in $V$.
Write $l_d\in \CH_d(\P(V))$ for the class of a projective linear subspace of dimension $d$ in $\P(V)$. The Chow group $\CH_d(\P(V))$
is infinite cyclic generated by $l_d$ for $d=0,1,\dots, n-1$.

In the general case, the kernel of the \emph{degree} homomorphism
\[
\deg:\CH_d(X)\to \CH_d(X_\sep)=\Z l_d=\Z
\]
with $X_\sep=X\times _F \Spec F_\sep$, where $F_\sep$ is a separable closure of $F$,
coincides with the torsion part of $\CH_d(X)$. The group $\CH_0(X)$ is torsion free (see \cite{Panin84} or \cite[Corollary 7.3]{CM06}).
Therefore, the classes in $\CH_0(X)$ of two closed points $x_1$ and $x_2$ are equal if and only if $\deg(x_1)=\deg(x_2)$.

Let $I\to X$ be the \emph{tautological} rank $n$ vector bundle (see \cite[page 83]{Srinivas91}).
Write $J$ for the dual $I^\vee$ of $I$.
The fiber of this bundle over a right ideal in $A$, a point of $X$, is the ideal itself. In the split case, when $A=\End(V)$,
where $V$ is a vector space of dimension $n$, a line $l\subset V$ as a point of $X=\P(V)$ corresponds to the right ideal
$\Hom(V,l)=l\tens V^\vee$ in $V\tens V^\vee=\End(V)$, where $V^\vee$ is the dual space of $V$.
Therefore, $I=O(-1)\tens V^\vee$ and $J$  is equal then to $O(1)\tens V$. 
%where $L_c$ is the canonical line bundle over $\P(V)$, dual of $L_t$.  
In the split case,
\[
X\times X=X\times\P(V)=\P_X(V)=\P_X(O(1)\tens V)=\P_X(J).
\]
Note that the projective linear group $\gPGL(V)$ acts on $\P(V)$ and the vector bundles $I$ and $J$.
In the general (non-split) case, twisting by the $\gPGL(V)$-torsor corresponding to the algebra $A$, we get an isomorphism
\[
X\times X\simeq \P_X(J),
\]
i.e., $X\times X$ is the projective vector bundle of $J$ over $X$ (with respect to the first  of the two projections $q_1, q_2:X\times X\to X$).

Let ${\cL}_t$ be the tautological line bundle  over $X\times X=\P_X(J)$.
In the split case, ${\cL}_t$ is the sub-bundle $q_1^*(O(1))\tens q_2^*(O(-1))$ of the
bundle $q_1^*(J)=q_1^*(O(1)) \tens V$. The canonical line bundle ${\cL}_c$, the dual of ${\cL}_t$,
is equal to $q_1^*(O(-1))\tens q_2^*(O(1))$ in the split case. Let $h\in \CH^1(X\times X)$ be the first Chern class of ${\cL}_c$.
In the split case, $h=h_2-h_1$, where $h_1$ and $h_2$ are the pull-backs to $X\times X$ of the class of a hyperplane in $X$
(of the first Chern class of $O(1)$) with respect to the two projections of $X\times X$ to $X$.

The element $h^{n-1-d}$ in $\CH^{n-1-d}(X\times X)$ can be viewed as a degree $d$ correspondence from $X$ to itself and hence
yields the homomorphism (see \cite[\S 62]{EKM})
\[
(h^{n-1-d})_*:\CH_0(X)\to\CH_{d}(X).
\]
In the split case,
\begin{multline}\label{odin}
(h^{n-1-d})_*(l_0)=(q_2)_*\(h^{n-1-d}q_1^*(l_0)\)=\\
(q_2)_*\((h_2-h_1)^{n-1-d}h_1^{n-1}\)=(q_2)_*\(h_1^{n-1} h_2^{n-1-d}\)=l_d,
\end{multline}
hence $(h^{n-1-d})_*$ is an isomorphism taking $l_0$ to $l_d$.

If $L/F$ is a finite field extension, the norm maps $N_{L/F}:\CH_i(X_L)\to \CH_i(X)$ (the push-forward maps
for the natural morphism $X_L\to X$) commute with the pull-back and
push-forward homomorphisms. It follows that
\begin{equation}\label{dva}
 (h^{n-1-d})_*\circ N_{L/F}=N_{L/F}\circ (h_L^{n-1-d})_*.
\end{equation}

Choose a splitting field extension $L/F$ for $A$ of (the smallest) degree $\ind(A)$.
The variety $X_L$ is a projective space over $L$. Let $e_d=e_d(A)\in\CH_d(X)$ be
the image of $l_d$ under the norm homomorphism
\[
N_{L/F}:\CH_d(X_L) \to \CH_d(X).
\]
By definition, $\deg(e_d)=\ind(A)$.

Applying $N_{L/F}$ to (\ref{odin}), written for $X_L$, we have
\begin{equation}\label{tri}
(h^{n-1-d})_*(e_0)=e_d
\end{equation}
in view of (\ref{dva}).

The degree $\ind(A)$ of $e_0$ is independent of the choice of $L$, so is $e_0$ 
since $\CH_0(X)$ is torsion free. It follows from (\ref{tri}) that $e_d$ is
also independent of the choice of $L$.

\begin{lemma}\label{genform}
If $K/F$ is a finite extension, then
\[
N_{K/F}(e_d(A_K))=\frac{[K:F]\ind(A_K)}{\ind(A)}\ e_d(A).
\]
\end{lemma}

\begin{proof}
The statement holds for $d=0$ since both sides have the same degree and $\CH_0(X)$ is torsion free. 
The general case follows from (\ref{dva}) and (\ref{tri}).
\end{proof}

For any $d=0,1,\ldots, n-1$ let $N_d(X)$ be the subgroup of $\CH_d(X)$ generated by the images of the norm maps
$N_{K/F}:\CH_d(X_K)\to \CH_d(X)$ over all finite splitting field extensions $K/F$ of $A$.

\begin{corollary}\label{indep}
The subgroup $N_d(X)$ of $\CH_d(X)$ is infinite cyclic generated by $e_d(A)$.
\end{corollary}

\begin{proof}
By the definition of $e_d$, we have $e_d\in N_d(X)$. Conversely, let $K/F$ be a finite splitting field extension of $A$.
As $X_K\simeq \P_K^{n-1}$, the group $\CH_d(X_K)$ is generated by the class $l_d=e_d(A_K)$ of a $d$-dimensional linear subspace
in $\P_K^{n-1}$. By Lemma \ref{genform}, $N_{K/F}(e_d(A_K))$ is contained in $\Z e_d(A)$, hence  $N_d(X)\subset \Z e_d(A)$.
\end{proof}

\begin{lemma}\label{corres}
Let $0\leq c,d\leq n-1$ and $u\in \CH^{n-1+c-d}(X\times X)$. Then the homomorphism $u_*:\CH_c(X)\to \CH_d(X)$ takes
$N_c(X)$ into $N_d(X)$.
\end{lemma}

\begin{proof}
The map $u_*$ takes a class $\beta$ from  $\CH_c(X)$ to $(\pr_2)_*(u (\pr_1)^*\beta)$. Let $\beta=N_{K/F}(\gamma)$,
where $K/F$ is a splitting field for $A$ and $\gamma\in \CH_c(X_K)$. Since the norm maps
commute with multiplication, pull-backs and push-forwards, we have
\[
(\pr_2)_*(u\pr_1^*\beta)=(\pr_2)_*(u\pr_1^*(N_{K/F}(\gamma)))=
N_{K/F}((\pr_2)_*u_K\pr_1^*(\gamma))\in N_d(X).\qedhere
\]
\end{proof}

The images of the degree map $\deg:\CH_0(X)\to\Z$ and its restriction on $N_0(X)=\Z e_0(A)$ coincide with $\ind(A)\Z$. It follows that
\begin{equation}\label{zerodeg}
\CH_0(X)=N_0(X)
\end{equation}
since $\CH_0(X)$ is torsion free.

We say that a morphism $g\colon Z\to Y$ is
\emph{$p$-surjective} if for every $y\in g(Z)$ the fiber of $g$
over $y$ has a closed point of degree prime to $p$ over $F(y)$.

\begin{lemma}\label{lem:finite-proj}
Let $F$ be an infinite field and $Z$ a projective variety of dimension $d>0$. 
\begin{enumerate}
  \item There is a finite morphism
$g\colon Z\to\PP^{d+1}_F$ with at most $d+1$ points in the geometric fiber over every point of $\PP^{d+1}_F$.
  \item If $p$ is a prime different from $\ch(F)$ such that $p>d+1$, then $g$ is $p$-surjective.
\end{enumerate}
\end{lemma}

\begin{proof}
$(1)$ We extend the argument given in \cite[\S1]{Kol} in the case $d=1$.
Let $Z$ be a closed subvariety of $\PP^r_F$ and $q=d+2$. We consider the vector space $W$
of $q$-tuples $\varphi=(\varphi_1,\ldots, \varphi_q)$ of forms of degree $q-1$ on
$\PP^r_F$. 
For every $z\in Z(\bar F)$, the subspace of tuples $\varphi$ with $\varphi_i(z)=0$ for all $i$ has codimension $q$.
Hence the subvariety of tuples in $W$ with a common zero on $Z$ has codimension at least $q-d=2$.
 
Let $z=(z_1,\ldots, z_q)$ be a tuple of distinct points of $Z(\bar F)$. For any $i$ there is a product of $q-1$
linear forms that is nonzero at $z_i$ and zero at all other points.
Hence the evaluation map $e_z$ from $W$ to the space of $q\times q$ matrices taking $\varphi$ 
to the matrix $e_{z}(\varphi)=(\varphi_i(z_j))$ is surjective. 
The variety of $q\times q$ matrices of rank at most $1$ has codimension
$q^2-(2q-1)=(q-1)^2$.

Let $C \subset Z^q$ be the open subscheme of $q$-tuples of pairwise distinct points, and set
\[
S = \{(z, \varphi)\in C \times W : \operatorname{rank} e_z(\varphi) \leq 1, \text{no column of $e_z(\varphi)$ zero}\}.
\]
By the above, $S$ has dimension $\leq qd + \dim W -(q-1)^2=\dim W - 1$, so the closure of its image in $W$ is a proper closed subset. 
As $F$ is infinite, there is $\varphi\in W(F)$ outside this closure and outside the common-zero locus.
Then $\varphi$ has no common zero on $Z$, so the morphism $g\colon Z\to\PP^{d+1}_F$ taking $z$ in $Z$
to $[\varphi_1(z):\ldots: \varphi_{q}(z)]$  is defined. Since $Z$ is projective, $g$ is proper. 
Let $w\in \P^{d+1}_F$ and let $\Omega\supset F(w)$ be an algebraically closed field. 
If $q$ distinct $\Omega$-points $z_1,\ldots , z_q$ of $Z$ mapped to $w$, then the columns of $e_z(\varphi)$ would be nonzero and proportional, and $(z, \varphi)$ would be an $\Omega$-point of $S$ over $\varphi$, which is impossible. 
Hence every geometric fiber of $g$, whose closed points are $\Omega$-points, has at most $q-1= d + 1$ points;
in particular $g$ has finite fibers and, being proper, is finite.

$(2)$ Let $z\in Z$ and $w=g(z)$. The separable degree of $F(z)/F(w)$ equals the
number of points above $z$ in a geometric fiber over $w$ and is at most
$d+1<p$. Since $\operatorname{char}F\ne p$, the inseparable degree of
$F(z)/F(w)$ is prime to $p$. Hence $p\nmid[F(z):F(w)]$, so $g$ is $p$-surjective.
\end{proof}

\begin{remark}\label{charrest}
Lemma \ref{lem:finite-proj} fails for fields of characteristic $p$. This is the only statement in the paper where we
need the assumption $\ch(F)\neq p$. In fact, in the case $\ch(F)= p$, the AI (Claude, Anthropic) found the following
argument. We say that a variety $Z$ of dimension $d$ satisfies the condition $(\ast)$ if $Z$ is a
finite union of locally closed subvarieties, each admitting a closed
embedding into a smooth variety of dimension at most $d+1$ over $F$. It is shown that Lemma \ref{lem:finite-proj}
holds for varieties satisfying $(\ast)$ and the group $\CH_d(X)$, where $X$ is the Severi-Brauer variety of an algebra of $p$-primary degree is generated by the classes $f_*[Z]$ for morphisms $f\colon Z\to X$ from
projective varieties $Z$ of dimension $d$ satisfying $(\ast)$. This is sufficient for the proof of Theorem \ref{thm:main}
in characteristic $p$.
\end{remark}

Let $A$ be a central simple algebra of degree $n$ over a field $F$ and $X$ the Severi-Brauer variety of $A$ of dimension $n-1$.
Let $Z$ be a variety of dimension $d$ over $F$ with a morphism
$f\colon Z\to X$ and a finite morphism $g\colon Z\to P:=\PP^{d+1}_F$.  

Let $I$ be the tautological vector bundle of right $A$-modules on $X$, $J=I^\vee$ the dual of $I$, and consider a left $A\tens_F O_P$-module
\[
M:=g_*(f^*J).
\]
Let $I\otimes_A M$ be the external tensor product on $X\times P$ and set
\[
 \zeta=c_n(I\otimes_A M)\in\CH_d(X\times P).
\]

\begin{lemma}\label{lem:proj}
We have $(\pr_2)_*\zeta=g_*[Z]$. If $\gcd(n,d+1)=1$ and $A$ is a
division algebra, then $(\pr_1)_*\zeta\in N_d(X)$.
\end{lemma}

\begin{proof}
Let $L$ be a splitting field of $A$. By base change \cite[Proposition~1.7]{Fulton84} and the isomorphism
$\CH^1(P)\simeq\CH^1(P_L)$ it suffices to compute $(\pr_2)_*\zeta$
over $L$.  Write $A_L=\End_L(V)$, then
$X_L=\P_L(V)$ and $I_L\simeq O(-1)\otimes_L V^\vee$. Let

\[
E=(g_L)_*(f_L^*O(1))\in K_0(P_L).
\]
As $I_L^\vee\simeq O(1)\otimes_L V$ we have
$M_L\simeq V\otimes_L E$ and hence
\begin{equation}\label{eq:split}
 [I]=nx,\qquad [I\otimes_A M]=x[E],
\end{equation}
where $x=[O(-1)]\in K_0(X_L)$. Let $h_1$ and
$h_2$ be the hyperplane classes of $X_L$ and $P_L$.

The sheaf $E$ has rank $0$ and vanishes outside
$g(Z)_L$. By \eqref{eq:twist} applied with $Y = P_L$, the projective space factor equal to 
$X_L$, $u = [E]$ (rank $s = 0$), and $j =-1$
and \eqref{eq:split} we have
\[
\zeta_L=c_n(O_{X_L}(-1) \otimes E)=\text{dimension $d$ part of}\ \Sum_{k\geq 0} c_k(E)(1-h_1)^{-k}.
\]
The right hand side is a linear combination of the terms $c_k(E) h_1^i$ such that $k+i=n$.
According to Lemma \ref{eq:pbf}, the only term that survives under the push-forward map
$(\pr_2)_*: \CH_d(X_L\times P_L)\to \CH_d(P_L)$ is $c_1(E)h_1^{n-1}$, so $(\pr_2)_*(\zeta_L)=c_1(E)$. 
It suffices to show that $c_1(E)=(g_L)_*[Z_L]$ in $\CH^1(P_L)$.

Let $\operatorname{Gr}(Y)$ be the graded group associated with the Grothendieck group of
coherent sheaves $K'_0(Y)$ with respect to the topological filtration and let $\varphi_Y:\CH_d(Y)\to \operatorname{Gr}_d(Y)$
be the canonical homomorphism (\cite[Example~15.1.5]{Fulton84}).
The  homomorphism $\varphi_{P_L}:\CH_d(P_L)\to \operatorname{Gr}_d(P_L)$ is an isomorphism with the inverse map
taking a sheaf $R$ to its cycle class $Z_d(R)=c_1(R)$  (\cite[Example~15.3.6]{Fulton84}). Let $Q=f_L^*O(1)$, so $[E]=(g_L)_*([Q])$ in $K_0(P_L)$ as $g_L$ is finite. Since $g_L$ is finite and $Q$ is invertible, we have
\[
c_1(E)=c_1((g_L)_*Q)=c_1((g_L)_*\varphi_{Z_L}(Z_d(Q))) = 
\]
\[
c_1(\varphi_{P_L}((g_L)_*Z_d(Q))) = (g_L)_*Z_d(Q) = (g_L)_*[Z_L].
\]
Thus $c_1(E)=(g_L)_*[Z_L]$.

In order to prove the second statement assume that $\gcd(n,d+1)=1$ and $A$ is a division algebra.
%Since $\CH_d(X)=0$ for $d\ge n$, we may assume that $d<n$. 
Let $y=[O(-1)]\in K_0(P)$. By Lemma \ref{eq:pbf} and
\cite[\S8, Theorem~4.1]{Quillen73} the restriction
$K_0(X\times P)\to K_0(X_L\times P_L)$ is injective with image
\[
 \Coprod_{0\le i\le n-1,\ 0\le j\le d+1}
 \ind(A^{\otimes i})\,\mathbb Z\,x^iy^j.
\]
Write $[E]=\sum_{j=0}^{d+1}a_jy^j$ with $a_j\in\mathbb Z$. By
\eqref{eq:split} the restriction of $[I\otimes_A M]$ is
$\sum_j a_jxy^j$ and hence $n=\ind(A)$ divides every $a_j$. As
$[I]=nx$ and the restriction is injective we obtain
\[
 [I\otimes_A M]=\Sum_{j=0}^{d+1}b_j\,[I]\,y^j,
\]
where $b_j=a_j/n\in\Z$. Let $C\subset\CH(X)$ be the subring generated by the Chern classes of
$I$. Since $u^{n+d+1}=0$ for $u\in\CH(X\times P)$ of positive degree,
by \eqref{eq:twist} applied with $Y = X$, the projective space factor equal to $P$, and $j$ varying, 
each $c([I]\,y^j)$ is a unit in $C[h_2]$. Hence
$c(I\otimes_A M)=\prod_j c([I]\,y^j)^{b_j}$ lies in $C[h_2]$. By Lemma 
\ref{eq:pbf} we have 
\[
(\pr_1)_*\zeta\in C\cap\CH_{d}(X)=C\cap\CH^{n-d-1}(X).
\]

By \cite[Proposition~3.5]{Karpenko17} every element of $C\cap\CH^{n-d-1}(X)$
is a sum of push-forwards from $X_K$ for finite extensions $K/F$ with
$\ind(A_K)$ dividing $n-d-1$. Since $\ind(A_K)$ divides
$\gcd(n,n-d-1)=\gcd(n,d+1)=1$, $K$ splits $A$. Hence
$(\pr_1)_*\zeta\in N_d(X)$.
\end{proof}

\begin{proposition}\label{prop:criterion}
Let $p$ be a prime and assume that $A$ is a division algebra of
$p$-power degree,
$1\le d\le p-2$ and $\CH_j(X)=N_j(X)$ for $j<d$. Let $Z$ be a variety of dimension $d$ over $F$ with a morphism
$f\colon Z\to X$ and a finite morphism $g\colon Z\to P:=\PP^{d+1}_F$.  If $g$ is
$p$-surjective, then $f_*[Z]\in N_d(X)$.
\end{proposition}

\begin{proof}
As $n$ annihilates $\CH_d(X)/N_d(X)$ \cite[Example~1.7.4]{Fulton84}, we may
work with coefficients in $\mathbb Z_{(p)}$.

As $I\otimes_A M$ vanishes outside $X\times g(Z)$ the class
$\zeta$ comes from $\CH_d(X\times g(Z))$ by
\cite[Proposition~1.8]{Fulton84}. Let $T\subset X\times g(Z)$ be a closed
subvariety of dimension $d$, let $t$ be the generic point of $T$ and let $w$
be the projection of $t$ in $g(Z)$. By $p$-surjectivity of $g$, there is
a point $z\in Z$ with $g(z)=w$ and $[F(z): F(w)]$ prime to $p$. The points of $X\times Z$
over $t$ and $z$
 are in a bijection with $\Spec R$, where $R=F(t)\tens_{F(w)} F(z)$.
The zero-cycle of $\Spec R$ is of degree $\dim_{F(t)} R$ prime to $p$.
Hence there is a point in the fiber of $1\times g$ of degree prime to $p$ over $t$. 
The closure of that point in $X\times Z$ pushes forward to a unit
multiple of $[T]$.
Hence $\zeta=(1\times g)_*\lambda$ for some
$\lambda\in\CH_d(X\times Z)$.

Let $\theta=(1\times f)_*\lambda\in\CH_d(X\times X)$ and consider the
commutative diagram
\[
\begin{tikzcd}[column sep=3.4em,row sep=1.6em]
& \CH_d(X) \\
\CH_d(X\times P) \arrow[d,"(\pr_2)_*"] \arrow[ur,"(\pr_1)_*"] &
\CH_d(X\times Z) \arrow[l,"(1\times g)_*"'] \arrow[r,"(1\times f)_*"]
            \arrow[d,"(\pr_2)_*"]  \arrow[u,"(\pr_1)_*"']  &
\CH_d(X\times X) \arrow[d,"(\pr_2)_*"] \arrow[ul,"(\pr_1)_*"']\\
\CH_d(P) & \CH_d(Z) \arrow[l,"g_*"'] \arrow[r,"f_*"] & \CH_d(X) .
\end{tikzcd}
\]
By the left square and Lemma~\ref{lem:proj} we have
$g_*(\pr_2)_*\lambda=(\pr_2)_*\zeta=g_*[Z]$. Since $g$ is finite,
$g_*[Z]$ is a nonzero multiple of the hyperplane class in $\CH_d(P)$.
Hence $g_*$ is injective on $\CH_d(Z)=\mathbb Z_{(p)}[Z]$ and
$(\pr_2)_*\lambda=[Z]$.

The projection $\pr_1\colon X\times X\to X$ is the projective bundle
of $J$. Let $h=c_1({\cL}_c)$ be the relative hyperplane
class in $\CH^1(X\times X)$. By \cite[Theorem~3.3(b)]{Fulton84} we have
\[
 \theta=\Sum_{i=0}^{d}h^{n-1-i}\pr_1^*\beta_i
\]
for some $\beta_i\in\CH_{d-i}(X)$. 
Since $n$ is a power of $p$ and $d + 1 < p$ we have
$\gcd(n,d+1)=1$ and
$\beta_0=(\pr_1)_*\theta=(\pr_1)_*\zeta\in N_d(X)$ by
\cite[Proposition~3.1(a)]{Fulton84} and Lemma~\ref{lem:proj}. Moreover
$\beta_i\in N_{d-i}(X)$ for $i>0$ by assumption.
By Lemma \ref{corres}, $(\pr_2)_*(h^{n-1-i}\pr_1^*\beta_i)\in N_d(X)$ for all $i\geq 0$.
It follows that 
\[
f_*[Z]=f_*(\pr_2)_*\lambda=(\pr_2)_*\theta\in N_d(X).\qedhere
\]
\end{proof}

\begin{theorem}\label{thm:main}
Let $F$ be a field and let $p$ be a prime different from $\ch(F)$. Let $X$ be the Severi-Brauer variety
of a central simple algebra $A$ over $F$ of $p$-primary degree. Then $\CH_d(X)=N_d(X)$ for
every $d$ with $0\le d\le p-2$. In particular, the groups  $\CH_d(X)$ are torsion free.
\end{theorem}
\begin{proof}
If the algebra $A$ is split, then $X\simeq\PP^{n-1}_F$ and the statement is obvious. Otherwise write
$A\simeq M_s(D)$ with $D$ a division algebra of degree at least $p$. Let $Y$ be the Severi-Brauer variety
of $D$. By \cite[Corollary 1.3.2]{Karpenko96}, $\CH_d(X)\simeq\CH_d(Y)$ and $N_d(X)\simeq N_d(Y)$ under
this isomorphism taking $e_d(A)$ to $e_d(D)$ for all $d<\deg(D)$.
Thus we may assume
that $A$ is a nontrivial division algebra. Since every finite division ring is
commutative, $F$ is infinite.

We prove the statement by induction on $d$. The case $d=0$ follows from (\ref{zerodeg}) as $\CH_0(X)$ is torsion free.
Assume that $1\le d\le p-2$ and $\CH_j(X)=N_j(X)$ for $j<d$. For each closed subvariety
$Z\subset X$ of dimension $d$, by Lemma~\ref{lem:finite-proj} there
exists a finite $p$-surjective morphism $Z\to\PP^{d+1}_F$. By
Proposition~\ref{prop:criterion} with $f$ the inclusion $Z\hookrightarrow X$,
we have $[Z]\in N_d(X)$. The classes $[Z]$ generate $\CH_d(X)$, which completes the induction.
\end{proof}

\begin{corollary}\label{lambdas}
The maps $(h^{n-1-d})_*:\CH_0(X)\to\CH_{d}(X)$ are isomorphisms taking $e_0(A)$ to $e_d(A)$
for $d=0,1,\dots, p-2$.
\end{corollary}
\begin{proof}
By Theorem \ref{thm:main}, $\CH_0(X) = \Z e_0$ and $\CH_d(X) = \Z e_d$, and (\ref{tri}) gives 
$(h^{n-1-d})_*(e_0)= e_d$.
\end{proof}

\begin{remark}
The inequality $d\le p-2$ in Theorem \ref{thm:main} is sharp. If $A$ is a division algebra of degree $n = p^k$,
the degree of the $(p-1)$-cycle $c_{n-p}(I)$, where
$I$ is the tautological vector bundle over $X$, is equal to $\binom{n}{p}$. This
integer is divisible by $p^{k-1}$ but not by $p^k$. Thus $\CH_{p-1}(X)$ admits a cycle of degree not divisible by $p^{k}$
but $N_{p-1}(X)=p^k \Z$, so $\CH_{p-1}(X)\neq N_{p-1}(X)$.
\end{remark}

\section{Cycle modules and spectral sequences}\label{seccyc}

Let $Z$ be a variety over a field $F$ and let $M_*$ be a cycle module over $Z$ (see \cite[\S 2]{Rost98a}). This is a collection of
abelian groups $M_n(z)$
for $n\in\Z$ and a point $z:\Spec L\to Z$ over $F$ having certain compatibility properties.
We write $K_*$ for the cycle module over $\Spec F$ given by (Quillen's) $K$-groups (see \cite[Remark 2.5]{Rost98a}).

For an integer $r\geq 0$,
denote by $Z^{(r)}$ the set of points of $Z$ of codimension $r$.  We write
$A^r(Z,M_n)$ for the homology group of the complex \cite[\S 5]{Rost98a}
\[
\Coprod_{z\in Z^{(r-1)}}M_{n-r+1}(z)\stackrel{\partial}{\llg}
\Coprod_{z\in Z^{(r)}}M_{n-r}(z)\stackrel{\partial}{\llg}
\Coprod_{z\in Z^{(r+1)}}M_{n-r-1}(z).
\]
For example, $A^r(Z,K_r)$ is the Chow group $\CH^r(Z)$ of classes of codimension $r$ algebraic cycles on $Z$.
If $Z$ is smooth, $A^*(Z,K_*$) is a graded commutative ring \cite[\S 14]{Rost98a}.

If $f:Y\to Z$ is a flat morphism of equidimensional varieties and $M$ a cycle module over $Y$, for every $n\in \Z$,
there is a spectral sequence \cite[Corollary 8.2]{Rost98a}
\[
E_1^{r,s}(f,n)=\Coprod_{z\in Z^{(r)}}A^s(f\inv(z),M_{n-r})
\Rightarrow A^{r+s}(Y, M_{n}),
\]
where $f\inv(z)$ is the fiber of $f$ over $z\in Z$.

We will be considering the projections $f_W:W\times Z\to Z$ with $Z$ and $W$ smooth varieties and $M_*=K_*$.
In this case $f_W\inv(z)=W_{F(z)}:=W\tens_F F(z)$.
The associated spectral sequence
\[
E_1^{r,s}(f_W,n)=\Coprod_{z\in Z^{(r)}}A^s(W_{F(z)},K_{n-r})
\Rightarrow A^{r+s}(W\times Z, K_{n})
\]
is concentrated in the finite area $0\leq r\leq\dim Z$, $0\leq s\leq\dim W$ and $r+s\leq n$.

Such spectral sequences have the following functorial properties. A flat equidimensional morphism $h:W\to W'$  yields
a pull-back morphism of spectral sequences
\[
h^*:E_*^{*,*}(f_{W'},n)\to E_*^{*,*}(f_W,n)
\]
for every $n$ as flat pull-back on complexes preserves the filtration over $Z$.
If $h$ is a proper morphism, we have a push-forward morphism of spectral sequences
\[
h_*:E_*^{*,*}(f_{W},n)\to E_*^{*,*-c}(f_{W'},n-c),
\]
where $c=\dim W-\dim W'$ since proper push-forward along a map over $Z$ preserves the filtration.
Multiplication by $\mu\in \CH^k(W)$ gives a morphism of the spectral sequences
\[
E_*^{*,*}(f_{W},n)\to E_*^{*,*+k}(f_{W},n+k),
\]
via Rost's products, which are compatible with the filtration over $Z$.

More generally, every correspondence $\lambda$ between proper $W$ and $W'$ of degree $i$ (see \cite[\S 63]{EKM}) yields a morphism
\[
\lambda^*:E_*^{*,*}(f_{W},n)\to E_*^{*,*-i}(f_{W'},n-i)
\]
defined as the composition
\[
E_*^{*,*}(f_{W},n)\to E_*^{*,*}(f_{W\times W'},n)\to E_*^{*,*+d-i}(f_{W\times W'},n+d-i)\to E_*^{*,*-i}(f_{W'},n-i),
\]
where $d=\dim W$, the first map is the pull-back morphism for the projection $W\times W'\to W$, the middle morphism is given by multiplication by
$\lambda\in\CH^{d-i}(W\times W')$ and the last one is the push-forward morphism for the proper projection  $W\times W'\to W'$.

\section{Two cycle modules}\label{twocycle}

Let $A$ be a central simple algebra over $F$. The first cycle module $K_*^{QA}$ over $F$ is defined by
\[
K_n^{QA}(L)=K_n(A_L)
\]
for a field extension $L/F$ (similar to \cite[Remark 1.12]{Rost98a}).
The reduced norm map $\Nrd:K_n(A_L)\to K_n(L)$ exists for $n=0,1$ and $2$ (see \cite[\S 6]{MerkSus82}).
These reduced norms commute with the residue maps \cite{MerkSus92}. In particular, we have homomorphisms
\[
\Nrd^{QA}:A^1(Y,K_2^{QA})\to A^1(Y,K_2)
\]
for every variety $Y$ over $F$.

Let $X$ be the Severi-Brauer variety of $A$ with $\dim(X)=d$.
We will be using another cycle module $K_*^A$ over $F$ defined by
\[
K_n^A(L)=A^d(X_L,K_{d+n})
\]
(see \cite[\S 7]{Rost98a}).
The push-forward homomorphism for the morphism $X_L\to\Spec(L)$ yields a map $N:A^d(X_L,K_{d+n})\to K_n(L)$
and therefore,
a morphism of cycle modules $N:K_*^A\to K_*$. In particular, we have a homomorphism
\[
\Nrd^{A}:A^1(Y,K_2^{A})\to A^1(Y,K_2).
\]

There is a morphism of cycle modules $\eta:K_*^{A}\to K_*^{QA}$ given by the
natural homomorphism $A^d(X_L,K_{d+n})\to K_n(A_L)$ \cite[\S 2]{MerkSus92}.
For a field extension $L/F$ and closed point $x$ of $X_L$ and $n=0,1,2$, the composition 
\[
K_n(L(x)) \simeq K_n(A_{L(x)}) \xra{N_{L(x)/L}} K_n(A_L)\xra{\Nrd} K_n(L),
\]
where the first map is given by Morita equivalence, coincides with the norm map since $\Nrd$ commutes with norms, and 
the composition of $\Nrd$ with Morita isomorphism is the identity. It follows that we have a commutative diagram
\[
\begin{tikzcd}[column sep={2cm,between origins}, row sep={1.5cm,between origins}]
  K^A_n(L) \arrow[rr, "\eta_n"] \arrow[dr, "N"'] & &  K^{QA}_n(L)  \arrow[dl, "\Nrd"] \\
  &  K_n(L)  &
\end{tikzcd}
\]
The maps $\eta_n$ are isomorphisms for $n=0$ and $1$  by \cite[Theorem 1]{MerkSus92}.
It follows that the images of the maps $\Nrd^{QA}$ and $\Nrd^{A}$ coincide in the commutative diagram
\[
\begin{tikzcd}[column sep={2cm,between origins}, row sep={1.5cm,between origins}]
  A^1(Y, K^A_2) \arrow[rr, "\eta"] \arrow[dr, "\Nrd^{A}"'] & & A^1(Y, K^{QA}_2)  \arrow[dl, "\Nrd^{QA}"] \\
  &  A^1(Y, K_2)  &
\end{tikzcd}
\]
for every $Y$.

If $A$ is split, $K_*^{QA}=K_*^A=K_*$.

\section{Higher Chern classes}\label{cclasses}

Let $X$ be a smooth variety. There are Chern classes (see \cite[Section 2]{Gillet81}):
\[
c_{i,n}: K_n(X) \to A^{i-n}(X, K_i)
\]
for $i\geq n\geq 0$ in the notation of \cite{Suslin91a}. Besides the classical Chern classes (when $n=0$), we will only need the classes
\[
c_i:=c_{i+1,1}: K_1(X) \to A^{i}(X, K_{i+1}).
\]

There is the following product formula (see \cite[Proposition 4.1]{Shinder14}).

\begin{proposition}\label{chern}
If $x\in K_0(X)$ is the class of a line bundle $L$ over $X$ and $y\in K_1(X)$, we have
\[
c_{i}(xy)=\Sum_{j=0}^{i} (-1)^j\tbinom{i}{j}\ h^j\cdot c_{i-j}(y),
\]
where $h$ is the first (classical) Chern class of $L$ in $A^1(X, K_1)=\CH^1(X)$.
\end{proposition}

Let $E\to X$ be a vector bundle of rank $n$ and $\gSL(E)$ the group scheme over $X$ of determinant $1$ automorphisms of $E$.
We will be using the following result due to Suslin \cite[Th. 4.2]{Suslin91a} (see the definition of an almost exterior algebra in this paper).

\begin{proposition}\label{sus}
If $X$ is a smooth variety and $E\to X$ a vector bundle of rank $n$, the ring $A^*(\gSL(E),K_*)$ is an almost exterior algebra over $A^*(X,K_*)$ with generators
$c_1(\beta), c_2(\beta),\dots, c_{n-1}(\beta)$, where $\beta\in K_1(\gSL(E))$ is the generic element.
In particular,
\[
\CH(\gSL(E))\simeq \CH(X).
\]
\end{proposition}

The following statement is proved in \cite[Lemma 2.9]{Shinder14}.

\begin{lemma}\label{addline}
Let $X$ be a smooth variety, $E\to X$ a vector bundle and $L\to X$ a line bundle.
Then there is a canonical isomorphism $\gSL(E\tens L)\simeq \gSL(E)$ and the equality $\beta'=q^*[L]\cdot\beta$ holds in
$K_1(\gSL(E\tens L))=K_1(\gSL(E))$, where $\beta\in K_1(\gSL(E))$ and $\beta'\in K_1(\gSL(E\tens L))$ are the generic elements
and $q:\gSL(E)\to X$ is the natural morphism.
\end{lemma}

\begin{example}\label{shin}
Let $X$ be the Severi-Brauer variety of a central simple $F$-algebra $A$ and let
$G=\gSL_1(A)$ be the algebraic group of reduced norm $1$ elements in $A$. By \cite[Proposition 2.8]{Shinder14},
$G\times X\simeq \gSL(J)$, where the vector bundle $J=I^\vee$ over $X$ was defined in Section \ref{sbvar}.

More generally, for every $m>0$, we have $\gSL_1\(M_m(A)\)\times X\simeq \gSL(J^m)$, where $J^m=J\oplus\cdots\oplus J$ ($m$ times).
\end{example}

\section{A reduction}\label{redred}

As above, $G=\gSL_1(A)$ for a central simple algebra $A$ of degree $n$ over $F$.
There is a canonical isomorphism (see \cite[Part 2, Proposition 7.3]{GMS})
\[
A^1(G,K_2)\simeq \Z.
\]
The group $A^1(G,K_2)$ does not change under field extensions.

For every commutative $F$-algebra $R$, there is a natural composition
\[
G(R)\hookrightarrow (A_R)^\times\to K_1(A_R),
\]
where $A_R=A\tens_F R$.

Consider the generic point $\xi\in G(F[G])$ and its image $\xi_{F(G)}$
in $G(F(G))$. Let $\alpha$ be the image of $\xi$ under the map
\[
G(F[G])\to K_1(A_{F[G]}),
\]
and let $\alpha_{F(G)}$ be the image of $\xi_{F(G)}$ under the map
\[
G(F(G))\to K_1(A_{F(G)}).
\]

We will prove that
$\alpha_{F(G)}$ is nontrivial in $K_1(A_{F(G)})$ when $A$ is a central simple algebra such that $\ind(A)$ is not square-free.

Filtering the category of coherent
$A\tens_F\cO_G$-modules by codimension of support as in \cite[\S
7.5]{Quillen73}, we get the Brown-Gersten-Quillen spectral sequence (see \cite[\S 7]{Quillen73})
\[
E_1^{r,s}= \Coprod_{g\in G^{(r)}}K_{-r-s}(A_{F(g)})\Rightarrow
K_{-r-s}(A_{F[G]}).
\]
In particular,
\[
E_2^{r,s}=A^r(G,K^{QA}_{-s})
\]
and the first term of the topological filtration on $K_1(A_{F[G]})$ is equal to
\[
K_1(A_{F[G]})^{(1)}=\Ker\(K_1(A_{F[G]})\to K_1(A_{F(G)})\).
\]
The spectral sequence yields then a homomorphism
\[
\varepsilon:K_1(A_{F[G]})^{(1)}\to E_{\infty}^{1,-2} \hookrightarrow E_2^{1,-2}=A^1(G, K_2^{QA}).
\]

If $\alpha_{F(G)}$ is trivial
in $K_1(A_{F(G)})$, then $\alpha\in K_1(A_{F[G]})^{(1)}$. Therefore, we have an element $\varepsilon(\alpha)\in A^1(G, K_2^{QA})$.

We compute $\varepsilon(\alpha)$ in the split case when $G=\gSL_n$ and
\[
\alpha\in K_1(A_{F[G]})=K_1(F[G])=K_1(G).
\]

\begin{lemma}\label{image}
In the split case, the element $\varepsilon(\alpha)$ coincides with $c_1(\alpha)$ in $A^1(G,K^{QA}_2)=A^1(G,K_2)=\Z$
and generates this group.
\end{lemma}

\begin{proof}
Let $H:=\gGL_n$ and $\beta\in K_1(H)$ be the element given by the generic
matrix. By \cite[Theorem 3.10]{Suslin91a}, $\gamma_{i+1}(\beta)\in
K_1(H)^{(i)}$ for all $i\geq 0$, where $\gamma$ is the
gamma operation (for the definition see \cite[page 65]{Suslin91a}), and the image of $-\gamma_2(\beta)$ under the
canonical homomorphism
\[
K_1(H)^{(1)}\ra A^1(H,K_2)
\]
is equal to $c_1(\beta)$. On the other hand, the sum of
$\gamma_{i}(\beta)$ for all $i\geq 1$ coincides with
$\Lambda^n(\beta)=\det(\beta)$ by \cite[page 65]{Suslin91a}. Hence
$-\gamma_2(\beta)\equiv \beta-\det(\beta)$ modulo
$K_1(H)^{(2)}$.

Pulling back with respect to the embedding of $G$ into $H$
we have $-\gamma_2(\alpha)\equiv \alpha$ modulo $K_1(G)^{(2)}$
since $\det(\alpha)$ is trivial and therefore, the image of $\alpha$ under the
homomorphism $K_1(G)^{(1)}\ra A^1(G,K_2)$ is equal to
$c_1(\alpha)$.

By \cite[Theorem 2.7]{Suslin91a}, $c_1(\alpha)$
generates the group $A^1(G,K_2)$.
\end{proof}

Let $L/F$ be a splitting field of $A$. We have a commutative diagram

\[
\xymatrix{
K_1(A_{F[G]})^{(1)} \ar^{\varepsilon}[r]\ar[d]  &   A^1(G, K_2^{QA}) \ar[d]\\
K_1(A_{L[G]})^{(1)} \ar^{\varepsilon}[r]  &   A^1(G_L, K_2^{QA})  \ar@{=}[r] &  \Z.}
\]
The right vertical homomorphism factors as follows:
\[
A^1(G, K_2^{QA})\xra{\Nrd^{QA}} A^1(G, K_2)\iso A^1(G_L, K_2)= A^1(G_L, K_2^{QA}).
\]
Assume that $\alpha_{F(G)}$ is trivial
in $K_1(A_{F(G)})$. Then $\alpha\in K_1(A_{F[G]})^{(1)}$. By Lemma \ref{image},  $\varepsilon(\alpha)_L$ is a generator in
$A^1(G_L, K_2^{QA})=\Z$. It follows that
the image of $\varepsilon(\alpha)$ under the map $\Nrd^{QA}:A^1(G, K_2^{QA})\to A^1(G, K_2)=\Z$
is equal to $\pm 1$, therefore, $\Nrd^{QA}$ is surjective.

We have proved the following proposition.

\begin{proposition}\label{firstred}
Let $A$ be a central simple algebra over  $F$ and $G=\gSL_1(A)$.
Suppose that the map $\Nrd^{QA}:A^1(G, K_2^{QA})\to A^1(G, K_2)=\Z$ is not surjective. Then
$\alpha_{F(G)}$ is nontrivial in $K_1(A_{F(G)})$, i.e., Suslin's
Conjecture holds for $A$.
\end{proposition}

Let $A$ be a central simple $F$-algebra such that $\ind(A)$ is not square-free, i.e., $\ind(A)$ is
divisible by $p^2$ for a prime integer $p$. We will prove that $\SK_1(A)$ is nontrivial generically.
Replacing $F$ by a field extension over which $A$ has index exactly $p^2$ (for example, one can take the function
field of the generalized Severi-Brauer variety $\SB(p^2, A)$ and use the index reduction formula in \cite{Blanchet91}) and replacing $A$ by
a Brauer equivalent division algebra, we may assume that $A$ is a division algebra of degree $p^2$
as $\SK_1$ is Morita invariant.

We will prove that if $A$ is a division algebra of degree $p^2$, then the map $\Nrd^{QA}$ is not surjective.
Recall that the maps $\Nrd^{QA}$ and $\Nrd^{A}$ have the same images (see Section \ref{twocycle}). 
Therefore, it suffices to prove that the map
$\Nrd^{A}:A^1(G, K_2^{A})\to A^1(G, K_2)=\Z$ is not surjective.

\section{A spectral sequence}\label{specseq}

Let $A$ be a central simple $F$-algebra of degree $n=p^2$ for a prime $p\neq\ch(F)$ and $X$ the Severi-Brauer variety of $A$ with $d:=\dim(X)=n-1$.
We would like to find an appropriate description of the group $A^1(G, K_2^{A})$ via the algebraic cycles on $G\times X$, where $G=\gSL_1(A)$.

Consider the spectral sequence associated with the projection
$q:G\times X\ra G$ (see Section \ref{seccyc})

\begin{equation}\label{spectralnew}
E_1^{r,s}=E_1^{r,s}(q,d+2)=\Coprod_{g\in G^{(r)}}A^s(X_{F(g)},K_{d+2-r})
\Rightarrow A^{r+s}(G\times X, K_{d+2}).
\end{equation}
We have $E_1^{r,s}=0$ if $s >d$ and
\[
E_2^{r,d}=A^r(G, K^A_2)
\]
by the definition of the cycle module $K^A_*$.
There are no nontrivial differentials arriving at $E_{\geq 2}^{r,d}$.

\begin{proposition}\label{difftriv}
We have $E_2^{i,d+2-i}=0$ for $i=2,3,\dots, p$. In particular,
\[
A^1(G, K^A_2)=E_2^{1,d}=E_3^{1,d}=\dots =E_{p}^{1,d}.
\]
\end{proposition}

\begin{proof}
Fix an $i=2,3,\ldots, p$ and consider the spectral sequence
\begin{equation}\label{mooresc}
 \widehat E_1^{r,s}:=E_1^{r,s}(q, d+i)=\Coprod_{g\in G^{(r)}}A^s(X_{F(g)},K_{d+i-r})
\Rightarrow A^{r+s}(G\times X, K_{d+i}).
\end{equation}
(In particular, $\widehat E_1^{r,s}=E_1^{r,s}$ if $i=2$.)
By dimension reason, there are no nontrivial differentials starting or arriving at $\widehat E_{\geq 2}^{i,d}$,
hence $\widehat E_{\infty}^{i,d}=\widehat E_{2}^{i,d}$.
The homomorphism 
\[
\CH^{d+i}(G\times X)=A^{d+i}(G\times X, K_{d+i})\to \widehat E_{\infty}^{i,d}=\widehat E_2^{i,d}
\]
induced by (\ref{mooresc}) is surjective since the terms $\widehat E^{r, d+i-r}$ with $r < i$ vanish ($s > d$). By Proposition \ref{sus}, since $G\times X=\gSL(J)$ (see Example \ref{shin}),
\[
\CH^{d+i}(G\times X)=\CH^{d+i}(X)=0
\]
as $d+i>\dim(X)$. It follows that $\widehat E_2^{i,d}=0$.

The correspondence $h^{d-i+2}$ on $X\times X$ of degree $i-2$ considered in Section \ref{sbvar}
gives a map
\[
(h^{d-i+2}_L)_*:\CH_0(X_L)\to\CH_{i-2}(X_L)
\]
that is an isomorphism by Corollary \ref{lambdas} for every field extension $L/F$.

The correspondence $h^{d-i+2}$ yields also a morphism between the spectral sequences (\ref{mooresc}) and (\ref{spectralnew}).
Note that $\widehat E_1^{i+1,d}=0=E_1^{i+1,d-i+2}$.
It follows we have a surjective homomorphism
\[
\widehat E_2^{i,d} \to E_2^{i,d-i+2}.
\]
As $\widehat E_2^{i,d}=0$, the group $E_2^{i,d+2-i}$ is also trivial.
\end{proof}

By Proposition \ref{difftriv}, we have a differential $\delta$ in the $p^{th}$ page of the spectral sequence (\ref{spectralnew}):
\[
A^1(G,K^A_2) = E_p^{1,d}   \xra{\ \delta\ }  E_p^{p+1,d+1-p}.
\]

\begin{proposition}\label{firstnew}
If $\ind(A)=p$, the image
of $\Ker(\delta)$ under the homomorphism
\[
\Nrd^A:A^1(G,K^A_2)\to A^1(G,K_2)=\Z
\]
is equal to $p\Z$.
\end{proposition}

We will prove this proposition in Section \ref{proof1}.

\medskip

Let $A$ be a division algebra of degree $p^2$ over $F$. Choose a field extension $K/F$ such that $\ind(A_K)=p$
(for example, take $K = F(\operatorname{SB}(p, A))$; index reduction formula in \cite{Blanchet91} gives $\ind(A_K)= p$) and set
$\widetilde A=A_{K}$,
$\widetilde X=X_{K}$, $\widetilde G=G_{K}$ and write $\widetilde E_*^{r,s}$ for the terms of the spectral
sequence (\ref{spectralnew}) associated with the projection $\widetilde G\times
\widetilde X\ra \widetilde G$. We have the following commutative
diagram
\[
\begin{CD}
 A^1(G,K^A_2)  @= E_p^{1,d}   @>\delta>>  E_p^{p+1,d+1-p}     \\
@VVV   @VVV   @VV\kappa V    \\
A^1(\widetilde G,K^{\widetilde A}_2)  @= \widetilde E_p^{1,d}
@>\widetilde \delta>>  \widetilde E_p^{p+1,d+1-p},       \\
\end{CD}
\]
where $\delta$ and $\widetilde \delta$ are the differentials in the $p^{th}$ pages of
the spectral sequences.

\begin{proposition}\label{secondnew}
If $A$ is a degree
$p^2$ division algebra, then $\kappa:E_p^{p+1,d+1-p}\ra \widetilde
E_p^{p+1,d+1-p}$ is the zero map.
\end{proposition}

We will prove this proposition in Section \ref{proof2}.

\section{Main theorem}\label{mainthm}

We deduce the main theorem from Propositions \ref{firstnew} and \ref{secondnew}.
The notations of Section \ref{specseq} are used.

\begin{theorem}\label{mainnew}
Let $A$ be a central simple algebra over a field $F$ such that $\ind(A)$ is not divisible by $\ch(F)$. 
If $\ind(A)$ is not square-free, then there is a field extension $L/F$
such that $\SK_1(A_L)\neq 0$.
\end{theorem}

\begin{proof}
We may assume that $A$ is a division algebra of degree $p^2$ for a prime integer $p$.
Recall that $\ind(\widetilde A)=p$.

By Propositions \ref{firstnew} (applied to the algebra $\widetilde A$) and \ref{secondnew}, the
image of the composition
\[
E_p^{1,d}\ra\widetilde E_p^{1,d}=A^1(\widetilde G,K_2^{\widetilde A})\xra{\Nrd^{\widetilde A}}
A^1(\widetilde G,K_2)=\Z
\]
is contained in $p\Z$. Indeed, let $x \in  E_p^{1,d}$ and $\tilde x$ its image in $\widetilde E_p^{1,d}$. 
Then  $\tilde{\delta}(\tilde x)=\kappa(\delta(x))=0$ by Proposition \ref{secondnew}, so 
$\tilde x\in\Ker(\tilde{\delta})$ and $\Nrd^{\widetilde{A}}(\tilde x) \in p\Z$ by Proposition \ref{firstnew} applied to $\widetilde{A}$.
(Recall that $A^1(G, K_2) \to A^1(\widetilde{G}, K_2)$ is the identity on $\Z$ under the canonical identifications.)

On the other hand, this composition coincides
with
\[
E_p^{1,d}=A^1(G,K_2^A)\xra{\Nrd^A}A^1(G,K_2)=\Z.
\]
Therefore, the norm homomorphism $\Nrd^A:A^1(G,K_2^A)\to A^1(G,K_2)$
is not surjective. This finishes the
proof of the theorem by Proposition \ref{firstred} since $\Im({\Nrd^{QA}})=\Im({\Nrd^{A}})$.
The element $\alpha_{F(G)}$ is nontrivial and has reduced norm $1$, hence it lies in $\SK_1(A_{F(G)})$. So $L = F(G)$ works.
\end{proof}

A variety $Z$ over $F$ is called a \emph{retract rational} variety if there exist rational morphisms
$\alpha:Z\dashrightarrow\P^m$ and $\beta:\P^m\dashrightarrow Z$ for some $m$ such that the composition $\beta\circ\alpha$ is
defined and equal to the identity of $Z$.

Let $G$ be an algebraic group over $F$. Recall that two $F$-rational points $g_0, g_1\in G(F)$ are
\emph{$R$-equivalent} if there is a rational morphism $\gamma:\A^1\dashrightarrow G$ defined at $0$ and $1$ such that $\gamma(0)=g_0$
and $\gamma(1)=g_1$ (see \cite{Gille97}). The group of equivalence classes is denoted $G(F)/R$. 

If $G:=\gSL_1(A)$ for a central simple $F$-algebra $A$, then $G(F)/R$
is isomorphic to $\SK_1(A)$ by \cite[\S 18.2]{Voskresenski98}.

\begin{corollary}\label{retrat}
Let $A$ be a central simple algebra over $F$  such that $\ind(A)$ is not divisible by $\ch(F)$. Then the following are equivalent:
\begin{enumerate}
\item The algebraic group $\gSL_1(A)$ is a retract rational variety;

\item $\SK_1(A_L)=0$ for every field extension $L/F$;

\item  The index $\ind(A)$ is square-free.
\end{enumerate}
\end{corollary}

\begin{proof}
$(1)\Rightarrow (2)$: If $G:=\gSL_1(A)$ is a retract rational variety, then $G_L$ is so for every field extension $L/F$.
In view of \cite[Proposition 11]{Colliot77}, the group of $R$-equivalence classes $G(L)/R\simeq \SK_1(A_L)$ is trivial.

\medskip

\noindent $(2)\Rightarrow  (3)$  is Theorem \ref{mainnew}.

\medskip

\noindent $(3)\Rightarrow (1)$ follows from \cite[Proposition 2.4]{Gille09} (see also \cite[Proposition 5.1]{KM13} for prime degree).\qedhere

\end{proof}

\section{Chow ring of $G$}\label{chowgg}

The results of this section will be used in the proof of Proposition \ref{secondnew}
in Section \ref{proof2}.

Let $G=\gSL_1(A)$ for a central simple algebra $A$ over $F$.

\begin{lemma}\label{firstp}
If $\ind(A)$ is a $p$-power, then
\begin{enumerate}
  \item The factors $K_0(G)^{(i/i+1)}$ of the topological filtration
on $K_0(G)$ are trivial for $i>0$.
  \item The Chow groups $\CH^i(G)$ are trivial for $i=1,2,\dots, p$.
  \item $p\cdot \CH^{p+1}(G)=0$.
\end{enumerate}
\end{lemma}

\begin{proof}
The first statement follows from the equality
$K_0(G)=\Z$ proved in \cite[Theorem 4.1]{Suslin91a}.
Since for a splitting field $L/F$ of $A$ of degree $\ind(A)$ we have $\CH(G_L)=\Z$ by \cite[Theorem 2.7]{Suslin91a}, the
groups $\CH^i(G)$ are $p$-primary torsion if $i>0$. It follows from $(1)$
by \cite[Example 15.3.6]{Fulton84} that $(i-1)!\CH^i(G)=0$ for $i>0$.
Then $(2)$ and $(3)$ follow.
\end{proof}

Suppose that $\ind(A)$ is a $p$-power.
Consider the Brown-Gersten-Quillen spectral sequence \cite[\S 7]{Quillen73}
\[
E_2^{r,s}= A^r(G, K_{-s})\Rightarrow K_{-r-s}(G).
\]
It follows from Lemma \ref{firstp} that
\[
A^1(G,K_2)=E_2^{1,-2}=E_3^{1,-2}=\dots =E_p^{1,-2}.
\]
Moreover, by \cite[\S 3]{KM14} (see also \cite[Theorem 3.4]{Merkurjev10}), there are no nontrivial differentials arriving at
$E_*^{p+1,-p-1}$ on pages $2,3,\dots, p-1$ and $p+1$. Therefore,
\[
\CH^{p+1}(G)=E_2^{p+1,-p-1}=E_3^{p+1,-p-1}=\dots =E_p^{p+1,-p-1}
\]
and the only differential arriving at $E_{\geq 2}^{p+1,-p-1}$ appears on the $p^{th}$ page:
\[
\delta: A^1(G,K_2)=E_p^{1,-2}\to E_p^{p+1,-p-1}=\CH^{p+1}(G).
\]
By Lemma \ref{firstp}(1),
\[
\Coker(\delta)=E_{p+1}^{p+1,-p-1}=E_{\infty}^{p+1,-p-1}=K_0(G)^{(p+1/p+2)}=0,
\]
hence the map $\delta$ is surjective.

Write $z\in \CH^{p+1}(G)$ for the image under $\delta$ of the canonical generator of the group $A^1(G,K_2)=\Z$.
Thus, $\CH^{p+1}(G)$ is a cyclic group  annihilated by $p$ and generated by $z$. The following proposition generalizes
\cite[Theorem 9.7]{KM14}.

\begin{proposition}\label{chowg}
Suppose that $\ind(A)=p$, i.e., $A=M_k(B)$ and $G=\gSL_k(B)$ for some $k$ and a central division algebra $B$ of degree $p$. Then
\[
\CH^*(G)=\Z\oplus (\Z/p\Z) z\oplus (\Z/p\Z) z^2\oplus\cdots\oplus (\Z/p\Z) z^{p-1}.
\]
\end{proposition}

\begin{proof}
Induction on $k$. The case $k=1$ is done in \cite[Theorem 9.7]{KM14}.

Let $H=\gSL_{k-1}(B)$. We view $H$ as a subgroup of $G$ with respect
to the embedding $x\mapsto \diag(1,x)$. Consider the closed
subvariety $V$ of the affine space $B^{2k}$ consisting of tuples
$(b_1,\ldots,b_k,c_1,\ldots,c_k)$ such that $\sum b_ic_i=1$. The morphism
\[
f:G\to V,\quad\quad a=(a_{ij})\mapsto
(a_{11},\ldots,a_{1k},a'_{11},\ldots,a'_{k1}),
\]
where $(a'_{ij})=a\inv$, is an $H$-torsor over $V$. For
any field extension $L/F$, in the exact sequence of Galois
cohomology
\[
G(L)\xra{f(L)} V(L)\ra H^1(L,H)\xra{r} H^1(L,G)
\]
the map $r$ is a bijection (both degree $1$ cohomology sets are identified with
$L\m/\Nrd(B_L\m)$ and $r$ is the identity map by \cite[Cor. 29.4]{Book}). Hence $f$ is surjective on $L$-points and therefore,
$f\inv(v)\simeq H_{F(v)}$ for every $v\in V$.

Let $W$ be the open subset of the affine space $B^{k}$ consisting of
all tuples $(b_1,\ldots,b_k)$ such that $\sum b_i B=B$. We have
$\CH^i(W)=0$ for $i>0$. The obvious projection $V\ra W$ is an affine
bundle, hence by the homotopy invariance property,
\begin{equation}\label{formula}
\CH^i(V)\simeq \CH^i(W)=0
\end{equation}
for every $i>0$.

For every $m$, consider the spectral sequence associated
with the morphism $f$:
\[
E_1^{r,s}=E_1^{r,s}(f,m)=\Coprod_{v\in V^{(r)}}A^s(H_{F(v)},K_{m-r})\Rightarrow
A^{r+s}(G, K_m).
\]
Note first that $\delta$ is natural for pull-back along $H_L\hookrightarrow G_L$. Second, the restriction 
$A^1(G, K_2)\to A^1(H, K_2)$ sends the canonical generator to the canonical generator, 
because the embedding $\SL_{k-1}(B)\hookrightarrow  \SL_k(B)$ has Rost multiplier $1$ (see \cite[Part 2, \S 7]{GMS}).
Therefore, $z$ restricts to the generator $z_1$ for $H$.

We claim that $E_2^{r,s}=0$ if $r+s=m$ and $r>0$. By induction, the group $A^s(H_{F(v)},K_{s})=\CH^s(H_{F(v)})$
is trivial unless $s=(p+1)i$ for $i=0,1,\dots, p-1$. In the latter case, for every $L/F$, 
the group $\CH^s(H_L)$ is generated by $z_{H_L}^i$: by induction if $\ind B_L = p$, and 
by \cite[Theorem 2.7]{Suslin91a} if $B_L$ is split.

It follows that the map
$\CH^r(V)\to E_2^{r,s}$ of multiplication by $z^i$ is surjective.
The claim follows from the triviality of $\CH^r(V)$ for $r>0$.

By the claim, $\CH(G)\simeq \CH(H_{F(V)})$. The induction hypothesis implies that $\CH^{p+1}(G)$ is a cyclic group of order $p$
generated by $z$.
The statement of the proposition follows by induction.
\end{proof}

\begin{corollary}\label{gener}
Let $A$ be a central simple algebra of degree $p^2$. Then for every field extension $L/F$ such that $\ind(A_L)\leq p$, the map
\[
\CH(G)\ra\CH(G_{L})
\]
is surjective.
\end{corollary}

\begin{proof}
Recall that $z\in\CH^{p+1}(G)$. If $A_L$ is split, $\CH(G_{L})=\Z$ and the statement is obvious.
If $\ind(A_{L})= p$,
by Proposition \ref{chowg}, the element $z_{L}$ generates the ring $\CH(G_{L})$, whence the result.
\end{proof}

\section{Proof of Proposition \ref{firstnew}}\label{proof1}

In this section, $A$ is a central simple algebra of degree $p^2$ and index $p$,
so that $A=M_p(B)$, where $B$ is a
division algebra of degree $p$. We write $S$ for the
Severi-Brauer variety $\SB(B)$ of dimension $p-1$. Recall that $S$ can be viewed as a closed
subvariety of the Severi-Brauer variety $X$ of $A$ via the right ideals of $M_p(B)$ coming from a summand $B\subset B^p$.

Write $M(X)$ for the Chow motive of $X$ (see \cite[Chapter XII]{EKM}).
The motive $M(X)$ is isomorphic to
$M(S)\oplus M(S)\{p\}\oplus\dots\oplus M(S)\{(p-1)p\}$ by \cite[Corollary 1.3.2]{Karpenko96}.

Consider the spectral sequence associated with the projection
$q_1:G\times S\ra G$:
\begin{equation}\label{spectral2new}
\bar E_1^{r,s}:=E_1^{r,s}(q_1,p+1)=\Coprod_{g\in
G^{(r)}}A^s(S_{F(g)},K_{p+1-r})\Rightarrow A^{r+s}(G\times S,
K_{p+1}).
\end{equation}
The motivic decomposition of $M(X)$ into direct sum of shifts of $M(S)$ is given by projector correspondences.
The correspondence functoriality 
of spectral sequences (Section \ref{seccyc}) splits the spectral sequence (\ref{spectralnew}) 
into a direct sum of shifted copies of (\ref{spectral2new}).

In rows $t = s + (p-1)p$ with $0 \leq s \leq p-1$, only the summand with $k = p-1$ contributes, since $t-kp$ must lie in $[0, p-1]$. That summand is realized by the push-forward $i_*$ along the closed embedding $S\hookrightarrow X$.

It follows that the maps
\[
\bar E_*^{r,s}\ra E_*^{r,s+d+1-p}
\]
are isomorphisms for $s=0,1,\dots, p-1$.

By Proposition \ref{difftriv}, we have $E_2^{i,d+2-i}=0$ for $i=2,3,\dots, p$. It follows that
$\bar E_2^{i,p+1-i}=0$ for $i=2,3,\dots, p$, i.e., all the terms but $\bar E_2^{p+1,0}$ on the diagonal $r+s=p+1$ on the page $\bar E_2^{*,*}$
are zero. Moreover, $A^0(S_L,K_0)=\Z$ and $A^0(S_L,K_1)=L^\times$ for every field extension $L/F$ as
$S$ is proper and geometrically integral. Therefore,
\begin{equation}\label{ch3new}
E_2^{p+1,d+1-p}=\bar E_2^{p+1,0}=\CH^{p+1}(G).
\end{equation}
It follows that
\[
A^1(G,K_2^A)=\bar E_2^{1,p-1}=\bar E_3^{1,p-1}=\dots =\bar
E_p^{1,p-1}
\]
and the only potentially nonzero differential starting at $\bar E_{\geq 2}^{1,p-1}$ appears on page $p$:
\[
A^1(G,K_2^A)=\bar E_p^{1,p-1}\xra{\bar\delta} \bar E_p^{p+1,0}.
\]
The spectral sequence (\ref{spectral2new}) yields then an exact sequence
\begin{equation}\label{es}
A^p(G\times S,K_{p+1})\ra \bar E_p^{1,p-1}\xra{\bar\delta} \bar
E_p^{p+1,0}.
\end{equation}
The differential $\delta:E_p^{1,d}\ra
E_p^{p+1,d+1-p}$ in (\ref{spectralnew}) is identified with the differential $\bar\delta:\bar
E_p^{1,p-1}\ra \bar E_p^{p+1,0}$ in (\ref{spectral2new}). Thus, to prove the proposition, it suffices to show
that the image of the composition
\[
A^p(G\times S,K_{p+1})\to \bar E_p^{1,p-1}=A^1(G,K_2^A)\xra{\Nrd^A}
A^1(G,K_2)=\Z
\]
is equal to $p\Z$.
This composition is the push-forward
homomorphism
\[
{(q_1)}_*: A^p(G\times S,K_{p+1})\ra A^1(G,K_2)=\Z
\]
with respect to the projection $q_1$ since edge maps are compatible with proper push-forward, 
so the composition is the push-forward along $S \to\Spec F$ applied fiberwise, which is ${(q_1)}_*$.

By Example \ref{shin} applied to the algebra $B$, we have $G\times S\simeq \gSL(J^p)$,
where $J$ is a vector bundle over $S$ of rank $p$.
In view of Proposition \ref{sus},
\[
A^p(G\times S,K_{p+1})=\CH^{p-1}(S)\cdot c_{1}(\beta)\oplus
\CH^{p-2}(S)\cdot c_{2}(\beta)\oplus\dots\oplus\CH^0(S)\cdot
c_{p}(\beta) ,
\]
where $\beta\in K_1(G\times S)$ is the generic element.

Since the group $A^1(G,K_2)$ does not change under field
extensions, it is sufficient to compute the image of $(q_1)_*$ over a field
extension $L/F$ splitting $A$. The group $G_L$
is isomorphic to $\gSL_{p^2}$. Let $\beta'\in K_1(G_L)$ be the class of the generic matrix.
The canonical bundle $J_L$ is isomorphic to $O(1)^p$. It follows
from Lemma \ref{addline} that
\[
\beta_L=q_2^*[O(1)]\cdot q_1^*(\beta')
\]
in $K_1(G_L\times S_L)$,
where $q_2:G\times S\ra S$ is the projection. By Proposition \ref{chern},
\[
c_{i}(\beta_L)=\Sum_{j=0}^{i}(-1)^j\tbinom{i}{j}\ q_2^*(h)^j \cdot c_{i-j}(q_1^*\beta')
\]
for every $i=1,2,\dots,p$, where $h\in \CH^1(S_L)$ is the first Chern class of $O(1)$
(the class of a hyperplane in $\CH^1(S_L)$). In view of Lemma \ref{image},
$c_{1}(\beta')$ is a generator of $A^1(G_L,K_2)=\Z$. By the
projection formula, the image of ${(q_1)}_*$ is the sum of the
subgroups
\[
\tbinom{i}{j}\cdot \deg\(\CH^{p-i}(S)\cdot h^j\)\cdot
c_{i-j}(\beta')
\]
in $A^1(G_L,K_2)=\Z$
over all $i=1,2,\dots, p$ and $j=0,1,\dots, i$. By dimension
reason, the subgroup is trivial if $j\neq i-1$.

Consider
the case $j=i-1$. If $p-i>0$, then the image of $\CH^{p-i}(S)$ in
$\CH^{p-i}(S_L)=\Z$ is equal to $p\Z$ (see for example \cite[Corollary 8.7.2]{MerkSus82}). Finally, if
$i=p$, the coefficient $\binom{i}{j}$ is equal to $p$. If moreover, $j=p-1$, the term is equal to 
$p c_1(\beta')$ in $A^1(G,K_2)$ which is $p$ under $A^1(G,K_2)=\Z$.
We proved that the image of $\Ker(\delta)$ under $\Nrd^A$ is equal to $p\Z$.

\section{Proof of Proposition \ref{secondnew}}\label{proof2}

%We assume that (\ref{gener}) holds.

In this section we assume that $A$ is a division algebra of degree $p^2$.

Since for every $i$ and $j$ with $i+j=d+2$ all the differentials starting at $E^{i,j}_{\geq 2}$
are trivial, the natural
homomorphism $E_2^{i,j}\ra E_p^{i,j}$
is surjective, hence it is sufficient to prove that the homomorphism
\[
E_2^{p+1,d+1-p}\ra \widetilde E_2^{p+1,d+1-p}
\]
is trivial.

Let $L/F$ be a field extension. Considering $X$ over a separable
closure of $L$ we get the homomorphisms
\[
A^i(X_L,K_{i+n})\ra A^i(X_{L_\sep},K_{i+n})^\Gamma=K_n(L)
\]
for $0\leq i\leq d$ and $n=0$ or $1$, where $\Gamma$
is the absolute Galois group of $L$. These homomorphisms induce the vertical maps in the
commutative diagram
\[
\begin{CD}
 E_2^{p+1,d+1-p}  @>>> \widetilde E_2^{p+1,d+1-p}     \\
@V{\varphi}VV   @VV{\widetilde\varphi}V    \\
 \CH^{p+1}(G)  @>>>  \CH^{p+1}(\widetilde G).   \\
\end{CD}
\]
Since $\ind(\widetilde A)=p$, it follows from $(\ref{ch3new})$ (applied to $\widetilde A$)
that $\widetilde\varphi$ is an isomorphism. Thus, it is sufficient
to prove that $\varphi=0$.

\begin{lemma}\label{fff}
For every field extension $L/F$,
\[
\Im\(\CH^{d+1-p}(X_L)\xra{\deg}\Z\)=
\left\{%
\begin{array}{ll}
   p\Z, & \hbox{if $\ind A_L=p^2$;} \\
    \Z, & \hbox{if $\ind A_L\leq p$.} \\
\end{array}%
\right.
\]
\end{lemma}

\begin{proof}
If $\ind A_L\leq p$, i.e., $A_L=M_p(B)$ for a central simple algebra $B$ over $L$, we have
$\CH^{d+1-p}(X_L)\simeq \CH^0(S)=\Z$, where $S$ is the Severi-Brauer variety of $B$. This proves the
second line in the equality.

Suppose $\ind A_L=p^2$. A standard argument with a Sylow $p$-subgroup of $\Gamma$ shows that
there is a field extension $K/L$ of degree $pm$, where $m$ is prime to $p$ such that
$\ind(A_K)=p$. Since $\gcd(pm,p^2)=p$, by the first part of the proof the image of the degree map
contains $p\Z$. But by \cite[Corollary 2.3]{Karpenko00}, $\Im(\deg)$ is contained in $p\Z$.
\end{proof}

\begin{remark}
Lemma \ref{fff} was proved in \cite[Th. 1]{Karpenko96II} under the assumption that the algebra $A$ is \emph{decomposable},
i.e., $A$ is a tensor product of two algebras of degree $p$.  By \cite[Theorem 1.20]{RTY}, we could have
assumed that $A$ is a decomposable algebra in the beginning of the proof of the main theorem.
\end{remark}

Let $Y=\SB(p,A)$ be the generalized Severi-Brauer variety
% (see \cite{Blanchet91} or \cite[Definition 1.16]{Book})
and set $m:=\dim(Y)=p^3-p^2$.
Consider the cycle module $M_*$ over $F$ defined by
 \[
 M_n(L)=A^{m}(Y_L,K_{n+m}).
 \]
There is the norm morphism $N:M_*\ra K_*$. The variety $Y$ has a point over a
field extension $L/F$ if and only if $\ind(A_L)\leq p$. It follows that
\[
\Im\(A^{m}(Y_L,K_{m})\xra{N}\Z\)=
\left\{%
\begin{array}{ll}
   p\Z, & \hbox{if $\ind A_L=p^2$;} \\
    \Z, & \hbox{if $\ind A_L\leq p$} \\
\end{array}%
\right.
\]
for every field extension $L/F$.
Therefore, by Lemma \ref{fff}, the image of $\varphi$ coincides with the image of the map
\[
\psi:A^{p+1}(G,M_{p+1})\ra A^{p+1}(G,K_{p+1})=\CH^{p+1}(G)
\]
induced by the norm map $N$. It is sufficient to prove
that $\psi=0$.

\bigskip

The spectral sequence for the projection
$G\times Y\ra G$,
\[
E_1^{r,s}=\Coprod_{g\in G^{(r)}}A^s(Y_{F(g)},K_{m+p+1-r})\Rightarrow
A^{r+s}(G\times Y, K_{m+p+1})
\]
yields a surjective homomorphism $\CH^{m+p+1}(G\times
Y)\ra A^{p+1}(G,M_{p+1})$ since $E_1^{r,s}=0$ if $s>m$ or $r+s>m+p+1$. The composition
\[
\CH^{m+p+1}(G\times Y)\ra A^{p+1}(G,M_{p+1})\xra{\psi}
A^{p+1}(G,K_{p+1})=\CH^{p+1}(G)
\]
is the push-forward homomorphism with respect to the projection
$G\times Y\ra G$. Thus, it suffices to show that the
push-forward homomorphism
\[
\CH^{m+p+1}(G\times Y)\ra \CH^{p+1}(G)
\]
is zero.

Since $\ind(A_{F(y)})\leq p$ for every $y\in Y$, it follows from Corollary \ref{gener}
that the map $\CH(G)\ra\CH(G_{F(y)})$ is surjective.
Then the proof of \cite[Lemma 88.5]{EKM} yields the following lemma.

\begin{lemma}\label{tensor}
The product homomorphism
\[
\CH(G)\tens\CH(Y)\ra \CH(G\times Y)
\]
is surjective.
\end{lemma}

\begin{proposition}\label{triv}
The push-forward homomorphism
\[
\CH^{m+p+1}(G\times Y)\ra \CH^{p+1}(G)
\]
is trivial.
\end{proposition}

\begin{proof}
By Lemma \ref{tensor}, $\CH^{m+p+1}(G\times Y)$ is generated by products $a \times b$ with 
$a\in \CH^i(G)$, $b\in \CH^j(Y)$ and $i + j = m + p + 1$. The push-forward to $G$ is $a\cdot\deg(b)$, 
which is nonzero only if $j = m$, so $b\in \CH_0(Y)$ and $i = p + 1$. 
Every closed point of $Y$ has degree divisible by $p$, and $p\cdot \CH^{p+1}(G) = 0$ by Lemma \ref{firstp}(3). 
So the push-forward is zero.
\end{proof}

This proves Proposition \ref{secondnew}.

%\bibliography{bibfile}
%\bibliographystyle{amsplain}

\end{document}